\documentclass[final,11pt]{article}%
\usepackage{stix2}
\usepackage{xcolor}
\usepackage{ifdraft}
\usepackage{appendix}
\usepackage{amsfonts}
\usepackage{amsmath}
\usepackage{amssymb}
\usepackage{amsxtra,amscd}
\usepackage[amsmath,hyperref,thmmarks]{ntheorem}
\usepackage{makeidx}
\usepackage{graphicx}
\usepackage{cprotect}
\usepackage[colorlinks=true,bookmarksnumbered=true,pdfpagemode=None,final]%
{hyperref}%
\providecommand{\U}[1]{\protect\rule{.1in}{.1in}}
\ifdraft{}{\usepackage{version}}
\ifdraft{}{\excludeversion{nt}}
\theoremnumbering{arabic}
\theoremheaderfont{\scshape}
\RequirePackage{latexsym}
\theorembodyfont{\slshape}
\theoremseparator{.}
\newtheorem{X}{X}[section]

\newtheorem{conjecture}[X]{Conjecture}

\newtheorem{E}[X]{}

\newtheorem{theorem}[X]{Theorem}

\theorembodyfont{\upshape}

\newtheorem{notation}[X]{Notation}
\newtheorem{plain}[X]{}

\theorembodyfont{\small}

\theorembodyfont{\normalsize}
\theoremstyle{nonumberplain}
\theoremsymbol{\ensuremath{_\Box}}

\qedsymbol{\ensuremath{_\Box}}
\newcommand{\df}{\smash{\lower.12em\hbox{\textup{\tiny def}}}}
\newcommand{\lsimeq}{\smash{\lower.24em\hbox{$\scriptstyle\simeq$}}}
\newcommand{\lsim}{\smash{\lower.30em\hbox{$\scriptstyle\sim$}}}
\newcommand{\lapprox}{\smash{\lower.30em\hbox{$\scriptstyle\approx$}}}
\newcommand{\dstyle}{\displaystyle}
\newcommand{\textnf}{\textnormal}
\DeclareMathOperator{\Coker}{Coker}
\DeclareMathOperator{\End}{End}

\DeclareMathOperator{\Hom}{Hom}
\DeclareMathOperator{\Ker}{Ker}

\newcommand{\CM}{\mathsf{CM}}
\newcommand{\LCM}{\mathsf{LCM}}
\newcommand{\LMot}{\mathsf{LMot}}
\newcommand{\Mot}{\mathsf{Mot}}
\newcommand{\Bd}{\mathrm{Bd}}

\DeclareFontEncoding{OT2}{}{} 

\def\mapsto{\DOTSB\mathchar"39AD }

\usepackage{wrapfig}

\usepackage{changepage}

\let\quoteOld\quote
\let\endquoteOld\endquote
\renewenvironment{quote}{\small\quoteOld}{\endquoteOld}

\usepackage[overload]{textcase}

\usepackage{xcolor}
\definecolor{bblue}{rgb}{0.0, 0.0, 0.6}

\usepackage{array}

\usepackage{microtype}

\usepackage{tikz}
\usepackage{tikz-cd}
\usetikzlibrary{matrix,arrows,positioning,decorations.pathmorphing}
\usetikzlibrary{decorations.markings,shapes.geometric}
\tikzset{commutative diagrams/column sep/Huge/.initial=12ex}
\tikzcdset{arrow style=math font}

\usepackage{wrapfig}

\usepackage[shortlabels]{enumitem}
\setitemize[1]{label=$\diamond$\hspace{0.07in}}
\setlist{topsep=0.1em,itemsep=0.1em,parsep=0.1em}

\setdescription{font=\normalfont}

\usepackage{url}
\usepackage{verbatim}

\usepackage[notcite,notref]{showkeys}

\usepackage{mathtools}

\newcommand{\eb}[1]{{\itshape\bfseries#1}}
\renewcommand{\emph}{\eb}

\usepackage{titletoc,titlesec}
\contentsmargin{2.0em}
\dottedcontents{section}[2.3em]{}{1.8em}{1pc}
\usepackage[nottoc]{tocbibind}

\titleformat*{\section}{\LARGE\bfseries}
\titleformat*{\subsection}{\Large\itshape}
\titleformat*{\subsubsection}{\scshape}
\titleformat*{\paragraph}{\itshape}

\usepackage{natbib}
\let\cite\citealt

\hypersetup{linkcolor=bblue,anchorcolor=bblue,citecolor=bblue,filecolor=bblue,urlcolor=bblue}
\hypersetup{pdftitle={Shimura Varieties},pdfauthor={J.S. Milne}}
\hypersetup{pdfsubject={none},pdfkeywords={none}}

\usepackage[papersize={6.5in,10.0in},margin=0.5in,pdftex]{geometry}

\begin{document}

\title{On the Hodge, Tate, and standard conjectures for abelian varieties}
\date{\today}
\author{J.S. Milne}
\maketitle

\hfill\begin{minipage}{3.2in}
\textit{To the memory of my teacher, John Tate, with regret
that he did not see this support for his vision.}
\end{minipage}\bigskip

This is a report on two preprints released by OpenAI on October 6, 2026,

\begin{itemize}
\item Milne's rationality conjecture for abelian varieties,\ 

\item The rational Hodge conjecture for CM abelian varieties.
\end{itemize}

\noindent placing them in context. In particular, we explain that it is now
possible to prove important cases of the Tate conjecture, Grothendieck's
standard conjecture of Hodge type, the Langlands--Rapoport conjecture, and the
rationality of Frobenius conjugacy classes.\footnote{Expanded version of my
notes for a talk at the University of Michigan, Ann Arbor, November 5, 2026.
An earlier version of this article was posted as 
hexagon:2611.00244.}

\section{The rationality conjecture\hfill}

\begin{notation}
\label{h1}Everything is $\otimes\mathbb{Q}{}$. For example, abelian varieties
are objects in the category in which $\Hom$s are $\Hom^{0}%
(A,B)=\Hom(A,B)\otimes\mathbb{Q}$. The Lefschetz classes are the classes in
the $\mathbb{Q}$-algebra generated by divisor classes. An abelian variety in
characteristic zero is CM if its endomorphism algebra is largest possible.
\end{notation}

\subsection{Statement of the rationality conjecture}

Let $\mathbb{Q}{}^{\mathrm{al}}$ be an algebraic closure of $\mathbb{Q}{}$ and
$w$ a place of $\mathbb{Q}{}^{\mathrm{al}}$ lying over $p$. The residue field
$\mathbb{F}{}$ at $w$ is an algebraic closure of $\mathbb{F}{}_{p}$.

\begin{plain}
\label{h2}Let $A$ be an abelian variety of dimension $n$ over $\mathbb{Q}%
{}^{\mathrm{al}}$ with good reduction to an abelian variety $A_{0}$ over
$\mathbb{F}$. Let $\gamma$ be an algebraic class on $A$ and $\delta$ a
Lefschetz class on $A_{0}$ of complementary codimension,
\[
\begin{tikzcd}
A\arrow[-]{d}&H^{2\ast}(A,\mathbb{Q}_{\ell}(\ast))\arrow{d}{\simeq}
&\gamma\arrow[mapsto]{r}&\gamma_{\ell}\\
A_{0}&H^{2\ast}(A_0,\mathbb{Q}_{\ell}(\ast))&\delta\arrow[mapsto]{r}
&\delta_{\ell},\,\,(\gamma_{\ell})_0.
\end{tikzcd}
\]
Then
\[
\langle(\gamma_{\ell})_{0}\cdot\delta_{\ell}\rangle\in H_{\mathrm{et}}%
^{2n}(A_{0},\mathbb{Q}{}_{\ell}(n))\simeq\mathbb{Q}{}_{\ell},
\]
and we can ask whether this $\ell$-adic number is a rational number
independent of $\ell$. In this case, the answer is obviously yes, because
$\gamma$ reduces to an algebraic class $\gamma_{0}$ on $A_{0}$ and
$\langle(\gamma_{\ell})_{0}\cdot\delta_{\ell}\rangle=\langle\gamma_{0}%
\cdot\delta\rangle\in\mathbb{Q}$,
\[
\begin{tikzcd}
\gamma\arrow[mapsto]{r}&\gamma_\ell\\
\delta,\gamma_0\arrow[mapsto]{r}&\delta_\ell,(\gamma_0)_\ell=(\gamma_\ell)_0.
\end{tikzcd}
\]
The conjecture says that the same should be true if $\gamma$ is an absolute
Hodge class.
\end{plain}

\begin{conjecture}
\label{h3}Let $A$ be an abelian variety over $\mathbb{Q}{}^{\mathrm{al}}$ with
good reduction at w. If $\gamma$ is an absolute Hodge class on $A$ and
$\delta$ is a Lefschetz class on $A_{0}$ of complementary dimension, then
$\langle\gamma_{0}\cdot\delta\rangle$, which a priori lies
in\footnote{Implicitly, $\ell\neq p$. There is also a $p$-factor, which I'm
ignoring for simplicity.} $\prod\mathbb{Q}_{\ell}$, actually lies in
$\mathbb{Q}\subset\prod\mathbb{Q}_{\ell}$.
\end{conjecture}

\begin{plain}
\label{h4}What is an absolute Hodge class? Let $A$ be an abelian variety over
$\mathbb{Q}{}^{\mathrm{al}}$. Deligne's theorem (1982,
2.11)\nocite{deligne1982} says that there exists a $\mathbb{Q}{}$-subspace
$\mathcal{B}{}^{r}(A)$ of $\prod\nolimits_{\ell}H_{\mathrm{et}}^{2r}%
(A,\mathbb{Q}{}_{\ell}(r))$ that is mapped isomorphically onto $H^{2r}%
(A_{\mathbb{C}{}},\mathbb{Q}{}(r))\cap H^{r,r}\subset\prod\nolimits_{\ell
}H_{\mathrm{et}}^{2r}(A,\mathbb{Q}{}_{\ell}(r))$ under every homomorphism
$\mathbb{Q}^{\mathrm{al}}\rightarrow\mathbb{C}$,
\[
\begin{tikzcd}
\dstyle\prod\nolimits_{\ell}H^{2r}(A,\mathbb{Q}_{\ell}(r))\arrow{r}{\simeq}
&\dstyle\prod\nolimits_{\ell}H^{2r}(A_{\mathbb{C}},\mathbb{Q}_{\ell}(r))\\
\mathcal{B}^{r}(A)\arrow{r}{\simeq}\arrow[hook]{u}
&H^{2r}(A_{\mathbb{C}},\mathbb{Q}(r))\cap H^{r,r}\arrow[hook]{u}.%
\end{tikzcd}
\]
The classes in $\mathcal{B}{}^{r}(A)$ are the absolute Hodge classes on $A$.

The condition for a class in $\prod\nolimits_{\ell}H_{\mathrm{et}}%
^{2r}(A,\mathbb{Q}{}_{\ell}(r))$ to be absolutely Hodge is transcendental, and
there is no rational $\gamma_{0}$. Whence the problem.
\end{plain}

\subsection{Proof of the rationality conjecture.}

\begin{theorem}
[OpenAI]\label{h6}The rationality conjecture is true for all abelian varieties.
\end{theorem}

\begin{plain}
\label{h7}There is an obvious approach to proving the conjecture. Let
$A,\gamma,\delta$ be as in the statement of the conjecture. If we can lift
$(A_{0},\gamma_{0},\delta)$ to $(A^{\prime},\gamma^{\prime},\delta^{\prime})$
in characteristic zero with $\gamma^{\prime}$ an absolute Hodge class and
$\delta^{\prime}$ a Lefschetz class,
\[
\begin{tikzcd}
(A,\gamma)\arrow{rd}
&&(A^{\prime},\gamma^{\prime},\delta^{\prime})\arrow{ld},\\
&(A_0,\gamma_0,\delta)
\end{tikzcd}
\]
then%
\[
\langle\gamma_{0}\cdot\delta\rangle=\langle\gamma_{0}^{\prime}\cdot\delta
_{0}^{\prime}\rangle=\langle\gamma^{\prime}\cdot\delta^{\prime}\rangle
\in\mathbb{Q},
\]
because $\gamma^{\prime}$ and $\delta^{\prime}$ are both absolute Hodge
classes. Sometimes it is possible to lift $(A_{0},\gamma_{0},\delta)$ and
sometimes it isn't. The problem is to show that it is possible to lift it
often enough to force rationality.
\end{plain}

\begin{plain}
\label{h8}First, two observations:

\begin{itemize}
\item an induction argument shows that it suffices to lift enough divisors
(not Lefschetz classes);

\item if $A$ is a polarized abelian variety, then%
\[
\text{NS}(A)_{\mathbb{Q}{}}\simeq\{u\in\End^{0}(A)\mid u^{\dagger}=u\},\quad
D_{u}\leftrightarrow u,
\]
where $\dagger$ is the Rosati involution defined by the polarization, so
lifting a divisor class is much the same as lifting an endomorphism.
\end{itemize}
\end{plain}

\begin{plain}
\label{h9}Lifting theorems for abelian varieties have a long history. In the
1940s, Deuring showed that it is always possible to lift an elliptic curve and
an endomorphism from characteristic $p$ to characteristic $0$. In the proof of
his part of the Honda--Tate theorem, Honda showed that it is always possible
to lift an abelian variety to a CM abelian variety in characteristic
zero.\footnote{It is not always possible to lift an abelian variety with an
endomorphism (even up to isogeny). Let $E$ be a field of degree $2g$ over
$\mathbb{Q}{}$ acting on an abelian variety $A$ of dimension $g$. In
characteristic zero, $E$ must be a CM-field, but in characteristic $p$ it need
not be.} The conjecture of Langlands and Rapoport predicts that the reduction
of any point on a Shimura variety lifts to a CM-point in the variety\ldots The
most recent lifting result is Theorem 2.2.7 of \cite{kisinZ2025}.
\end{plain}

\begin{plain}
\label{h10}It has long been known\footnote{See, for example, \cite{milne2008},
10.8.} that it suffices to prove the rationality conjecture for Weil classes
on CM abelian varieties. This means that we have the following.

\begin{itemize}
\item An abelian variety $A$ of CM-type over $\mathbb{Q}{}^{\mathrm{al}}$ (of
dimension $g$ say).

\item An action $\nu\colon E\rightarrow\End^{0}(A)$ of a CM field $E$ on $A$
such that the tangent space to $A$ at $0$ is a free $E\otimes_{\mathbb{Q}{}%
}\mathbb{Q}{}^{\mathrm{al}}$-module. This condition implies that the subspace
\[
\bigwedge\nolimits_{E}^{2r}H^{1}(A_{\mathbb{C}},\mathbb{Q})\subset
H^{2r}(A_{\mathbb{C}},\mathbb{Q}),\quad2r=\dim_{E}H^{1}(A_{\mathbb{C}{}%
},\mathbb{Q}{}),
\]
consists of Hodge classes (i.e., classes of type $(r,r)$). Correspondingly, we
get a $\mathbb{Q}{}$-vector space $W_{E}^{r}(A)$ of absolute Hodge classes on
$A$, whose elements are the Weil classes on $A$.

\item A polarization $\lambda$ of $A$ whose Rosati involution acts as complex
conjugation on $E$.
\end{itemize}

\noindent Given such a triple, we have to prove that $\langle\gamma_{0}%
\cdot\delta\rangle\in\mathbb{Q}{}$ for all Weil classes $\gamma$ on $A$ and
Lefschetz classes of codimension $g-r$ on $A_{0}$.
\end{plain}

\begin{plain}
\label{h11}We seek a set $S$ of Lefschetz classes on $A_{0}$ such that

\begin{enumerate}
\item $S$ is big enough:
\begin{align*}
\langle\gamma_{0}\cdot\delta\rangle &  \in\mathbb{Q}{}\text{ for all Weil
classes }\gamma\text{ and }\delta\in S\\
&  \implies\langle\gamma_{0}\cdot\delta\rangle\in\mathbb{Q}{}~\text{for all
Weil classes }\gamma\text{ and \textit{all }}\delta;
\end{align*}

\item $S$ is not too big: it is possible to lift $(A_{0},\nu_{0},\lambda
_{0},\delta)$ to characteristic zero.
\end{enumerate}

\noindent OpenAI gives the following answer. Let%
\[
U=\{u\in\End^{0}(A_{0})\mid u=u^{\dagger},\quad ue=\bar{e}u\text{ for all
}e\in E\};
\]
then%
\[
S=\{D_{u}^{r}\cdot\xi^{g-2r}\mid u\text{ is an invertible element of }U\}
\]
works. Here $\xi$ is the divisor class of the polarization.

Given $S$, it only takes a page to prove that it satisfies (a) and a couple of
pages to deduce (b) from the lifting theorem of Kisin and Zhou. See
\cite{madapusi2026}.
\end{plain}

\begin{plain}
\label{h12}There are precedents for this argument. For example, there is an
old theorem (\cite{zink1983}, 2.7) stating that, under some conditions, it is
possible to lift all semisimple subalgebras of $\End_{E}^{0}(A_{0})$, which
allows you to prove rationality for some Weil classes.
\end{plain}

\subsection{Applications}

\begin{plain}
\label{h5}There are many heuristic arguments proving results assuming a
sufficiently good theory of motives. Deligne's theorem makes it possible to
define a category of abelian motives over a field of characteristic zero with
all the properties Grothendieck's category would have if the Hodge conjecture
were known. The rationality conjecture makes it possible to extend this to
mixed characteristic (\cite{milne2009}). For example, there exists a diagram 
of tannakian categories,%
\[
\begin{tikzcd}
\Mot(\mathbb{Q}^{\mathrm{al}})\arrow[hookleftarrow]{r}
&\Mot^{\prime}(\mathbb{Q}^{\mathrm{al}})\arrow{d}\\
& \Mot(\mathbb{F}),
\end{tikzcd}
\]
with the expected properties. This was, in fact, the motivation for the
conjecture. With its proof, some heuristic arguments become proofs. Here, we
give only one.
\end{plain}

\begin{plain}
\label{h30}Let $A$ be an abelian variety over a number field $k$, and let
$G_{A}$ denote the Mumford--Tate group of $A_{\mathbb{C}}$. It follows from
Deligne's theorem that, after a finite extension of $k$, there are
well-defined Frobenius conjugacy classes in $G_{A}(\mathbb{Q}{}_{\ell})$,
$\ell$ a prime. It is an immediate consequence of the above theory of motives
in mixed characteristic that these are rational, i.e., arise from a single
conjugacy class in $G_{A}(\mathbb{Q})$. Cf.\ \cite{serre1994S},
12.6.\footnote{The weaker statement, in which the Mumford--Tate group is
replaced by the general linear group, was proved by Weil in the 1940s. As we
now explain, once one has the above theory of motives, the same argument proves
the stronger statement.
\par
For a reductive group scheme $G$ over $\mathbb{Q}$, let $\mathrm{cl}G$
denote the quotient of $G$ whose $\mathbb{Q}^{\mathrm{al}}$-points are
 the semisimple conjugacy classes in
$G(\mathbb{Q}^{\mathrm{al}})$. If $G$ and $H$ are reductive groups over
$\mathbb{Q}{}$, then a morphism $\Bd G\rightarrow\Bd H$ of the associated bands
defines a morphism $\mathrm{cl}G\rightarrow\mathrm{cl}H$.
\par
Let $A$ be an abelian variety over a number field $k$ with good reduction at a
place $w$ to an abelian variety $A_{0}$ over $\mathbb{F}_{q}$, and let
$\langle A\rangle^{\otimes}$ and $\langle A_{0}\rangle^{\otimes}$ respectively
denote the tannakian subcategories of $\Mot(k)$ and $\Mot(\mathbb{F}_{q})$
generated by $h^{1}A$ and $h^{1}A_{0}$. From \ref{h5}, we get a functor
$\langle A\rangle^{\otimes}\rightarrow\langle A_{0}\rangle^{\otimes}$ of
tannakian categories, and hence a morphism $\Bd P_{A}\rightarrow\Bd G_{A}$ of
bands. Here $G_{A}$ is the Mumford--Tate group of $A$ and $P_{A}$ is a
quotient of the Weil number group $P(q)$. The universal Frobenius element
$\pi_{\textrm{universal}}$ in $P(q)(\mathbb{Q})$ acts on $h^{1}A_{0}$
as its Frobenius endomorphism. It follows that the image of $\pi
_{\textrm{universal}}$ in $(\mathrm{cl}G_{A})(\mathbb{Q})$ under the maps%
\[
P(q)\rightarrow P_{A}\rightarrow\mathrm{cl}P_{A}\rightarrow
\mathrm{cl}G_{A}%
\]
is the rational conjugacy class sought.
\par
By contrast, a proof without motives is 80 pages (Ann.\ of Math.\ (2) 202 (2025),
no.\ 3, 1077-1156).}  
\end{plain}

\bigskip I was not surprised that my conjecture was proved --- indeed, for the
last twenty years I've been trying to persuade everyone that it was
accessible. However, as were most mathematicians, I was surprised by the next result.

\section{The Hodge conjecture for CM abelian varieties}

\begin{theorem}
[OpenAI]\label{h13}The Hodge conjecture is true for abelian varieties of CM type.
\end{theorem}

Why is this so important? After all, we know the Hodge conjecture for many
abelian varieties. We give three reasons.

\begin{plain}
\label{h14} We know the Hodge conjecture for any algebraic variety for which
the \textquotedblleft known\textquotedblright\ algebraic classes exhaust the
$\mathbb{Q}{}$-algebra of Hodge classes. For example, since we know the Hodge
conjecture for the $(1,1)$ Hodge classes, we know the conjecture for any
variety for which these classes generate the $\mathbb{Q}{}$-algebra of Hodge
classes. The numerous results of this nature tell us nothing about whether the
Hodge conjecture is true. For that, we have to prove the conjecture for a
class of algebraic varieties for which the known algebraic classes do not
exhaust the Hodge classes. The abelian varieties of CM type form an important 
such class.
\end{plain}

\begin{plain}
\label{h15}The Hodge conjecture for CM abelian varieties is not known to imply
the Hodge conjecture for all abelian varieties, but it is evidence for it. The
CM-points are dense in the moduli space of abelian varieties. If the space of
algebraic classes differs from the space of Hodge classes at some point, it
would be surprising if this did not persist over a CM point.
\end{plain}

\begin{plain}
\label{h16}Finally, as we shall see, once the Hodge conjecture is known for CM
abelian varieties, it is possible to prove other very interesting results.
\end{plain}

We now sketch the proof of the conjecture. Note that this all takes place over
$\mathbb{C}$, so much of it is complex analysis.

\begin{E}
[\cite{hazama2000,hazama2003}]\label{h17} It suffices to prove the conjecture
in codimension $2$.
\end{E}

The proof is combinatorial. Fix a (large) CM-field $K$ finite and Galois over
$\mathbb{Q}{}$ with Galois group $G$. To give a CM abelian variety over
$\mathbb{C}{}$ split by $K$, i.e., such that $\End^{0}(A)\otimes_{\mathbb{Q}%
{}}K$ is a product of matrix algebras over $K$, amounts to giving a finite
$G$-set $S$ and a subset $S^{+}$ of $S$ such that $S=S^{+}\sqcup\iota S^{+}$.
Here $\iota$ is complex conjugation on $K$. For example, if $A$ has complex
multiplication by a CM-algebra $E$, then $S=\Hom(E,K)$ and $S^{+}$ is the CM
type. If $A$ corresponds to $(S,S^{+})$, then it is possible to read off
$H^{\ast}(A,\mathbb{Q}{})$ with its Hodge structure from $(S,S^{+})$, and even
$H^{\ast}(A^{n},\mathbb{Q}{})$ because $A^{n}$ corresponds to the disjoint
union of $n$ copies of $(S,S^{+})$. Let $[K\colon\mathbb{Q}]=2m$. Let
$H_{1},\ldots,H_{m}$ be the coordinate hyperplanes in $\mathbb{R}^{m}$, and
take $S$ to be the set of connected regions of $\mathbb{R}{}^{m}%
\smallsetminus\bigcup H_{i}$ and $S^{+}$ the subset on which $x_{1}>0.$ For a
suitable action of $G$ on $\mathbb{R}^{m}$, hence on $(S,S^{+})$, there is a
CM abelian variety $A(S,S^{+})$ over $\mathbb{C}{}$ and Hazama proves:

\begin{enumerate}
\item for every $n\geq0$, the $\mathbb{Q}$-algebra $\mathcal{B}{}^{\ast}%
(A^{n})$ of Hodge classes is generated by the classes of codimension $\leq2$;

\item every CM abelian variety split by $K$ is isogenous to an isogeny factor
of $A^{n}$ for some $n$.
\end{enumerate}

\noindent Thus, if the Hodge conjecture holds in codimension $\leq2$ for
abelian varieties split by $K$, then it holds in all codimensions for
$A(S,S^{+})^{n}$ by (a), and hence for every CM abelian variety split by $K$
by (b).

\begin{E}
\label{h18} It suffices to prove the conjecture in dimension $2.$
\end{E}

The standard conjecture of Lefschetz type is known for abelian varieties: the
map on algebraic cycles%
\[
L^{n-4}\colon\mathcal{A}^{2}(A)\overset{\lsimeq}{\longrightarrow}\mathcal{A}%
{}^{n-2}(A)
\]
is an isomorphism. Here $L$ is the Lefschetz operator defined by a smooth
hyperplane section and $n=\dim A$.

\begin{E}
\label{h19} Proof of the conjecture in dimension $2$.
\end{E}

Thus, the problem comes down to mapping algebraic surfaces to\footnote{In
fact, instead of $A$, the proof works with a CM abelian variety of Weil type,
as in (c) of the proof of Proposition 5.1, \cite{deligne1982}.} $A$. Let $S$
be such a surface. If the rational Hodge structure $H^{1}(A,\mathbb{Q})$
occurs in $H^{1}(S,\mathbb{Q)}$, then $A$ is an isogeny factor of the Albanese
variety of $S$, and so we get a map $f\colon S\rightarrow A$.

For $S$ we take a Picard surface. These are quotients of the 2-dimensional
complex ball%
\[
\mathbb{B}{}^{2}=\left\{  (z_{1},z_{2})\in\mathbb{C}{}^{2}\mid|z_{1}%
|^{2}+|z_{2}|^{2}<1\right\}
\]
by a discrete subgroup of the group of automorphisms of a three-dimensional
vector space equipped with a hermitian form%
\[
\psi\colon V\times V\rightarrow E
\]
over a CM-field $E$ such that $\psi$ has signature $(2,1)$ at one embedding of
the totally real subfield of $E$ and signature $(3,0)$ at all other
embeddings. From \cite{liu2014,liu2021}, we find that the Hodge structure
$H^{1}(A,\mathbb{Q}{})$ occurs in $H^{1}(S,\mathbb{Q}{})$ for $S$ a Picard
surface. Now comes the hard part. We have to show that the cycle $f(S)$ is not
numerically equivalent to zero. For this, we have to prove that $Z\cdot
f(S)\neq0$ for some Hodge class $Z$ on $A$ of codimension 2. Here, we refer
the reader to \cite{hoften2026}, which in addition to the original OpenAI
manuscript draws on the manuscript \cite{bergeron2016} (which proves the Hodge
conjecture in small degrees for some arithmetic quotients of complex balls).

\section{The Hodge, Tate, and standard conjectures}

The Hodge, Tate, and Grothendieck standard conjectures were stated in the
1950s and 1960s, and have haunted mathematicians ever since. Except for
divisors on abelian varieties (Tate, Zarhin, Faltings), little progress has
been made in proving the conjectures.\footnote{On the last occasion that I saw
Tate, I asked him if he believed the Tate conjecture. He said he did for
divisors, but otherwise he had no idea. There is a similar statement in an
early letter from Tate to Serre.} Thus, the recent proofs for abelian
fourfolds have attracted considerable attention.\bigskip

\noindent%
\begin{tabular}
[c]{lll}\hline
Conjecture & Abelian fourfolds & General abelian varieties\\\hline
Hodge 1950 & Markman 2025\footnotemark & CM abelian varieties 2026 (OpenAI)\\
Tate 1963 & Broe 2026 (FF) & Divisors on AVs over finite fields 1966 (Tate)\\
&  & All AVs over finite fields 1999* (Milne)\\
Grothendieck 1968 & Ancona 2021 & All abelian varieties 2002* (Milne)
\end{tabular}
\footnotetext{In his 2026 ICM talk, Markman presented a general strategy for
proving the algebraicity of the Weil classes on abelian varieties of split
Weil type. This would imply OpenAI's result and be much stronger.} \medskip

\noindent Now we have the statements at right. The asterisk means that the
results were conditional on the Hodge conjecture for CM abelian varieties
until 2026. Since the proofs of the asterisked results have suddenly become
much more interesting (because unconditional), I shall explain them. Both are
applications of the theory of tannakian categories.\footnote{The lesson of
tannakian categories is that, as Galois taught us 200 years ago, groups are a
vital tool for understanding complicated mathematical situations. See my book,
\textit{Tannakian Categories}, a copy of which is available on my
website.}

\subsection{The Tate conjecture for abelian varieties over finite fields}

\begin{theorem}
[\textnf{\cite{milne1999LC,milne1999LM}}]\label{h20}The full Tate conjecture
holds for all abelian varieties over finite fields.
\end{theorem}

By contrast, the Tate conjecture is known for very few surfaces over finite
fields --- essentially only for $K3$-surfaces, and then only after fifty years
of struggle.

\begin{plain}
\label{h21}For a smooth projective variety $X$ over $\mathbb{F}_{q}$, the full
Tate conjecture says that%
\[
Z(X,t)\sim c(X)\cdot(1-q^{r}t)^{-\rho_{r}}\quad\text{as }t\rightarrow q^{-r},
\]
where $c(X)\neq0$ and $\rho_{r}$ is the rank of the group of numerical
equivalence classes of algebraic cycles of codimension $r$. Let $H^{i}%
(X_{Wet},\mathbb{Z}{}(r))$ denote the Weil-\'{e}tale cohomology of complex of
sheaves defined by Bloch's higher Chow groups, let $e\colon H^{2r}%
(X_{Wet},\mathbb{Z}{}(r))\rightarrow H^{2r+1}(X_{Wet},\mathbb{Z}{}(r))$ denote
cup-product with the canonical element of $H^{1}(k_{Wet},\mathbb{Z}{})$, and
let%
\[
\chi(X_{Wet},\mathbb{Z}(r))=\prod_{i\neq2r,2r+1}[H^{i}(X_{Wet},\mathbb{Z}%
{}(r))]^{(-1)^{i}}\frac{[\Ker(e)]}{[\Coker(e)]}.%
\]
The conjecture of Lichtenbaum and Milne\footnote{Lichtenbaum defined
$\chi(X_{Wet},\mathbb{Z}(r))$ and conjectured that it gives the non-$p$ part
of $c(X)$. The author added the term $q^{\chi(X,\mathcal{O}_{X},r)}$ to take
care of $p$ and simplified the definition of $\chi(X_{Wet},\mathbb{Z}(r))$.}
asserts that%
\[
c(X)=\pm\chi(X_{Wet},\mathbb{Z}(r))\cdot q^{\chi(X,\mathcal{O}_{X},r)},
\]
where $\chi(X,\mathcal{O}{}_{X},r)=\sum_{i\leq r,j}(-1)^{i+j}(r-i)\dim
H^{j}(X,\Omega_{X/k}^{i})$. This is now a theorem when $X$ is an abelian
variety. See \cite{milne2015}, Theorem 11 and Remark 12.
\end{plain}

\begin{plain}
\label{h32}Theorem \ref{h20} implies that the generalized Tate conjecture
holds for all abelian varieties over finite fields (\cite{milneR2009}, Theorem
1.10). Moreover, there exists a triangulated category of motivic complexes
with the expected properties if (and only if) rational equivalence with
$\mathbb{Q}$-coefficients coincides with numerical equivalence (ibid., Theorem 5.3).
\end{plain}

In addition to Theorem \ref{h13}, the proof of Theorem \ref{h20} relies on the
magical properties of Lefschetz classes on abelian varieties and a
serendipitous equality.

\begin{plain}
[Lefschetz classes]\label{h22}Let $k$ be an algebraically closed field. The
Lefschetz classes on abelian varieties have remarkable
properties.\footnote{Hazama also contributed to the theory of Lefschetz
classes on abelian varieties. For an abelian variety $A$ over $\mathbb{C}$, he
and Kumar Murty showed that the Lefschetz classes on $A$ are sometimes, and
sometimes not, the fixed classes of a connected algebraic group. The author
modified their argument to show that they are \textit{always} the fixed
classes of a \textit{not necessarily connected} algebraic group, and that this
is true more generally for abelian varieties over an arbitrary field and a
Weil cohomology theory. From this the magical properties of Lefschetz classes
on abelian varieties follow.} For example, the Lefschetz standard conjecture
holds for them%
\[
L^{g-2r}\colon\mathcal{D}^{r}{(A)}\overset{\lsimeq}{\longrightarrow
}\mathcal{D}^{g-r}{(A)}.
\]
For any morphism $f\colon A\rightarrow B$ of abelian varieties, $f_{\ast}$
maps Lefschetz classes to Lefschetz classes.\footnote{This should surprise the
reader, because it is (very) false for maps $f\colon X\rightarrow Y$ of
algebraic varieties. For example, let $Z$ be an algebraic cycle on $Y$ that is
not a Lefschetz class, and choose a subvariety $X$ of $Y$ in which $Z$ has
codimension $1$.} Numerical and homological equivalence agree on Lefschetz
classes for every Weil cohomology theory. Using Lefschetz classes on abelian
varieties, it is possible to define a category $\LMot(k)$ of \textquotedblleft
Lefschetz motives\textquotedblright. This is a canonically polarized tannakian
category over $\mathbb{Q}{}$ with the expected fibre functors, and it is
possible to describe its fundamental group.
\end{plain}

\begin{plain}
[A serendipitous equality]\label{h23}As before, let $\mathbb{Q}^{\mathrm{al}}$
denote an algebraic closure of $\mathbb{Q}$, let $w$ be a place of
$\mathbb{Q}^{\mathrm{al}}$ lying over $p$, and let $\mathbb{F}{}$ be the
residue field at $w$. We have a diagram of tannakian categories at left, and
the corresponding diagram of tannakian fundamental groups at
right,\footnote{The fundamental group of a tannakian category is an affine
group scheme \textit{in} the category. For the categories in question, the
fundamental groups are commutative, hence affine group schemes in the usual
sense.}%
\[
\begin{tikzcd} \CM(\mathbb{Q}^{\mathrm{al}})\arrow{d}
&\LCM(\mathbb{Q}^{\mathrm{al}})\arrow{l}\arrow{d}
&S\arrow[hook]{r}&T\\
\Mot(\mathbb{F})&\LMot(\mathbb{F})\arrow{l}
&G\arrow[hook]{r}\arrow[hook]{u}&L\arrow[hook]{u}
\end{tikzcd}
\]
where%
\[%
\begin{tabular}
[c]{lll}\hline
Category & Based on & Correspondences\\\hline
$\CM(\mathbb{Q}{}^{\mathrm{al}})$ & CM abelian varieties over $\mathbb{Q}%
{}^{\mathrm{al}}$ & algebraic classes\\
$\LCM(\mathbb{Q}{}^{\mathrm{al}})$ & CM abelian varieties over $\mathbb{Q}%
{}^{\mathrm{al}}$ & Lefschetz classes\\
$\Mot(\mathbb{F}{})$ & abelian varieties over $\mathbb{F}{}$ & algebraic
classes\\
$\LMot(\mathbb{F}{})$ & abelian varieties over $\mathbb{F}{}$ & Lefschetz
classes.
\end{tabular}
\ \
\]
The groups at right are affine group schemes of multiplicative type over
$\mathbb{Q}$, hence described by their character groups.

We know nothing about $G$ except that it is contained in $S$ (because of
Theorem \ref{h13}) and in $L$ (because Lefschetz classes are algebraic).

Let $P$ be the affine group scheme attached to the category of motives over
$\mathbb{F}{}$ when we assume the Tate and standard conjectures (see
\cite{milne1994a}). It is called the Weil-number pro-torus, and it fits into
the above diagram as follows,%
\[
\begin{tikzcd}
&S\arrow[hook]{r}&T\\
&G\arrow[hook]{r}\arrow[hook]{u}&L\arrow[hook]{u}\\
P\arrow[hook]{ru}\arrow[hook]{ruu}\arrow[hook]{rru}
\end{tikzcd}
\]
The outside maps are explicitly known. For any abelian variety $A$, there are
natural actions of both $G$ and $P$ on the cohomology of $A$. The first fixes
the algebraic classes and the second the Tate classes, so%
\[
\text{the Tate conjecture holds for all abelian varieties over }\mathbb{F}%
{}\iff P=G.
\]
Looking at the diagram, we see that we could prove that $P=G$ if $S$ and $L$
intersect in $P$. A priori, there is no reason to expect that this should be
true, but serendipitously\footnote{Of course, we could have $P=G$ without the
serendipitous equality --- we just wouldn't be able to prove it. It is the
serendipitous equality that makes possible this beautifully simple proof.} it
is,%
\[
P=L\cap S\quad\text{(intersection inside }T).
\]
This completes the sketch of the proof of Theorem \ref{h20}.\footnote{This
sketches a proof only of the Tate conjecture, not the full Tate conjecture. To
obtain the full Tate conjecture, one can use Clozel's theorem that $\ell$-adic
homological equivalence equals numerical equivalence for some $\ell$ and the
folklore theorem in \cite{tate1994}. Alternatively, there is an elementary
argument in the original article.}
\end{plain}

This section summarizes parts of \cite{milne1999LC,milne1999LM}.

\subsection{The Hodge standard conjecture for abelian varieties}

\begin{theorem}
[\cite{milne2002}]\label{h24}The standard conjecture of Hodge type holds for
all abelian varieties.
\end{theorem}

\begin{plain}
\label{h25}Let $A$ be a polarized abelian variety of dimension $g$. As the
Lefschetz standard conjecture holds for abelian varieties, we have an
isomorphism%
\[
L^{g-2r}\colon\mathcal{A}^{r}(A)\rightarrow\mathcal{A}^{g-r}(A)
\]
of spaces of algebraic classes. Here $L$ is the Lefschetz operator defined by
a smooth hyperplane section. Let%
\[
P^{r}(A)=\Ker\Big(\mathcal{A}^{r}(A)\xrightarrow{L^{g-2r+1}}\mathcal{A}%
{}^{g-r+1}(A))\Big).
\]
The Hodge standard conjecture says that the pairing%
\[
P^{r}(A)\times P^{r}(A)\rightarrow\mathbb{Q},\quad a,b\mapsto(-1)^{r}%
L^{g-2r}a\cdot b
\]
is positive definite for $0\leq r\leq g/2$.
\end{plain}

\begin{plain}
\label{h26}By a specialization argument, it suffices to prove the conjecture
over finite fields: if $A$ specializes to $A_{0}$, then $\mathcal{A}{}%
^{r}(A)\subset\mathcal{A}{}^{r}(A_{0})$, and the pairing for $A_{0}$ restricts
to the pairing for $A$.
\end{plain}

\begin{plain}
\label{h27}The Hodge standard conjecture has a tannakian interpretation. It
holds for a collection of algebraic varieties over a field $k$ if and only if
the category of motives generated by the varieties admits a polarization for
which the pairings coming from geometry are positive.
\end{plain}

\begin{plain}
\label{h28}Roughly speaking, a polarization on a tannakian category is a
compatible family of positive hermitian forms on the objects. There is an
elaborate, and deep, theory of polarizations on tannakian categories. For
example, if $G$ is an algebraic group over $\mathbb{R}{}$, then the
(tannakian) category of finite-dimensional representations of $G$ admits a
polarization if and only if $G$ is an inner form of a compact group.
\end{plain}

\begin{plain}
\label{h29}Hodge theory shows that the standard conjecture of Hodge type holds
in characteristic zero. Therefore $\CM(\mathbb{Q}{}^{\mathrm{al}})$ admits a
canonical polarization for which the geometric pairings are positive. The
proof of Theorem \ref{h24} uses the diagram%
\[
\begin{tikzcd}
\CM(\mathbb{Q}^{\mathrm{al}})\arrow{d}
&\LCM(\mathbb{Q}^{\mathrm{al}})\arrow{l}\arrow{d}
\\
\Mot(\mathbb{F})&\LMot(\mathbb{F})\arrow{l}
\end{tikzcd}
\]
and the theory of polarizations on tannakian categories to show that the
polarization on $\CM(\mathbb{Q}{}^{\mathrm{al}})$ passes to the quotient
tannakian category $\Mot(\mathbb{F}{})$.\footnote{Alongside the problem of
resolution of singularities, Grothendieck considered the proof of the standard
conjectures to be the most urgent task in algebraic geometry. He once told
Spencer Bloch that he hoped to see the standard conjectures proved in his
lifetime. In this, he was disappointed. With the proof of his conjectures for
abelian varieties, we can now construct the \textquotedblleft
abelian\textquotedblright\ part of his \textquotedblleft paradis
motivique\textquotedblright.}
\end{plain}

This section summarizes parts of \cite{milne2002}.

\subsection{Applications}

\begin{plain}
\label{h33} We now know that the category $\Mot(\mathbb{F})$ in \ref{h5} is
defined by algebraic cycles and the category $\Mot(\mathbb{Q}^{\mathrm{al}})$
is defined by almost-algebraic cycles.
\end{plain}

\begin{plain}
\label{h31} In their 1987 paper, Langlands and Rapoport prove their conjecture
for some simple Shimura varieties of PEL-type under the assumption of

\begin{itemize}
\item the Hodge conjecture for CM abelian varieties,

\item the Tate conjecture for abelian varieties over finite fields, and

\item the Hodge standard conjecture for abelian varieties.
\end{itemize}

\noindent In 1999 and 2002 I proved that the first of these conjectures
implies the remaining two. Now that the Hodge conjecture has been proved for
CM abelian varieties, all four statements are proved.
\end{plain}

Previously, the conjecture of Langlands and Rapoport was known only for the
Shimura varieties defined by quaternion algebras.

\begin{plain}
In \cite{milne1994b}, I proved that all Shimura varieties of abelian type with
rational weight can be realized as moduli varieties for motives in
characteristic $0$. I leave it as a challenge to the reader to extend this to
mixed characteristic, and to prove the conjecture of Langlands and Rapoport
following the heuristic argument they used to derive it. This will not only 
prove the conjecture, but explain why it
is true.\footnote{In their
1987 paper, Langlands and Rapoport derive their conjecture by an elegant
heuristic argument involving motives. It has been my contention for the last
forty years, that we should prove the conjecture by making this heuristic
argument rigorous. By contrast, the rest of the mathematical community has
contended that this is not possible, and has satisfied itself with proving
weak versions of the conjecture. The proof of
the rationality conjecture confirms my contention, and it didn't take AI. When I asked one expert in
July why no one was trying to prove my rationality conjecture, he responded
that no one had any serious ideas for approaching such statements. Three
months later, he was kicking himself.}
\end{plain}

\bibliographystyle{cbe}
\bibliography{HTS}

\begin{thebibliography}{}

\bibitem[\protect\astroncite{Bergeron et~al.}{2016}]{bergeron2016}
{\sc Bergeron, N., Millson, J., and Moeglin, C.} 2016.
\newblock The {H}odge conjecture and arithmetic quotients of complex balls.
\newblock {\em Acta Math.} 216:1--125.

\bibitem[\protect\astroncite{Deligne}{1982}]{deligne1982}
{\sc Deligne, P.} 1982.
\newblock Hodge cycles on abelian varieties (notes by {J}.{S}. {M}ilne), pp.
  9--100.
\newblock {\em In} Hodge cycles, motives, and {S}himura varieties, Lecture
  Notes in Mathematics. Springer-Verlag, Berlin.

\bibitem[\protect\astroncite{Hazama}{2000}]{hazama2000}
{\sc Hazama, F.} 2000.
\newblock Hodge cycles on abelian varieties of {$S_n$}-type.
\newblock {\em J. Algebraic Geom.} 9:711--753.

\bibitem[\protect\astroncite{Hazama}{2003}]{hazama2003}
{\sc Hazama, F.} 2003.
\newblock On the general {H}odge conjecture for abelian varieties of {CM}-type.
\newblock {\em Publ. Res. Inst. Math. Sci.} 39:625--655.

\bibitem[\protect\astroncite{Kisin and Zhou}{2025}]{kisinZ2025}
{\sc Kisin, M. and Zhou, R.} 2025.
\newblock Strongly compatible systems associated to semistable abelian
  varieties.
\newblock arXiv:2505.02165.

\bibitem[\protect\astroncite{Liu}{2014}]{liu2014}
{\sc Liu, Y.} 2014.
\newblock Relative trace formulae toward {B}essel and {F}ourier-{J}acobi
  periods on unitary groups.
\newblock {\em Manuscripta Math.} 145:1--69.

\bibitem[\protect\astroncite{Liu}{2021}]{liu2021}
{\sc Liu, Y.} 2021.
\newblock Fourier-{J}acobi cycles and arithmetic relative trace formula (with
  an appendix by {C}hao {L}i and {Y}ihang {Z}hu).
\newblock {\em Camb. J. Math.} 9:1--147.

\bibitem[\protect\astroncite{Madapusi}{2026}]{madapusi2026}
{\sc Madapusi, K.} 2026.
\newblock Milne's rationality conjecture via simultaneous lifting of {W}eil
  classes and endomorphisms.
\newblock hexagon:2610.00226v1.

\bibitem[\protect\astroncite{Milne}{1994a}]{milne1994a}
{\sc Milne, J.~S.} 1994a.
\newblock Motives over finite fields, pp. 401--459.
\newblock {\em In} Motives ({S}eattle, {WA}, 1991), volume 55, Part 1 of {\em
  Proc. Sympos. Pure Math.} Amer. Math. Soc., Providence, RI.

\bibitem[\protect\astroncite{Milne}{1994b}]{milne1994b}
{\sc Milne, J.~S.} 1994b.
\newblock Shimura varieties and motives, pp. 447--523.
\newblock {\em In} Motives ({S}eattle, {WA}, 1991), volume 55, Part 2 of {\em
  Proc. Sympos. Pure Math.} Amer. Math. Soc., Providence, RI.

\bibitem[\protect\astroncite{Milne}{1999a}]{milne1999LC}
{\sc Milne, J.~S.} 1999a.
\newblock Lefschetz classes on abelian varieties.
\newblock {\em Duke Math. J.} 96:639--675.

\bibitem[\protect\astroncite{Milne}{1999b}]{milne1999LM}
{\sc Milne, J.~S.} 1999b.
\newblock Lefschetz motives and the {T}ate conjecture.
\newblock {\em Compositio Math.} 117:45--76.

\bibitem[\protect\astroncite{Milne}{2002}]{milne2002}
{\sc Milne, J.~S.} 2002.
\newblock Polarizations and {G}rothendieck's standard conjectures.
\newblock {\em Ann. of Math. (2)} 155:599--610.

\bibitem[\protect\astroncite{Milne}{2008}]{milne2008}
{\sc Milne, J.~S.} 2008.
\newblock The {T}ate conjecture over finite fields ({AIM} talk).
\newblock v2.2, May 7, 2008, available on the author's website under articles;
  see also arXiv:0709.3040.

\bibitem[\protect\astroncite{Milne}{2009}]{milne2009}
{\sc Milne, J.~S.} 2009.
\newblock Rational {T}ate classes.
\newblock {\em Mosc. Math. J.} 9:111--141.

\bibitem[\protect\astroncite{Milne}{2015}]{milne2015}
{\sc Milne, J.~S.} 2015.
\newblock Addendum to ``{V}alues of zeta functions of varieties over finite
  fields''.
\newblock {\em Amer. J. Math.} 137:1703--1712.

\bibitem[\protect\astroncite{Milne and Ramachandran}{2009}]{milneR2009}
{\sc Milne, J.~S. and Ramachandran, N.} 2009.
\newblock Motivic complexes over finite fields and the ring of correspondences
  at the generic point.
\newblock {\em Pure Appl. Math. Q.} 5:1219--1252.

\bibitem[\protect\astroncite{Serre}{1994}]{serre1994S}
{\sc Serre, J.-P.} 1994.
\newblock Propri\'et\'es conjecturales des groupes de {G}alois motiviques et
  des repr\'esentations {$l$}-adiques, pp. 377--400.
\newblock {\em In} Motives ({S}eattle, {WA}, 1991), volume 55, Part 1 of {\em
  Proc. Sympos. Pure Math.} Amer. Math. Soc., Providence, RI.

\bibitem[\protect\astroncite{Tate}{1994}]{tate1994}
{\sc Tate, J.~T.} 1994.
\newblock Conjectures on algebraic cycles in {$l$}-adic cohomology, pp. 71--83.
\newblock {\em In} Motives (Seattle, WA, 1991), volume~55 of {\em Proc. Sympos.
  Pure Math.} Amer. Math. Soc.

\bibitem[\protect\astroncite{van Hoften and Sempliner}{2026}]{hoften2026}
{\sc van Hoften, P. and Sempliner, J.} 2026.
\newblock The {H}odge conjecture for {CM} abelian varieties.
\newblock hexagon:2610.00259v2.

\bibitem[\protect\astroncite{Zink}{1983}]{zink1983}
{\sc Zink, T.} 1983.
\newblock Isogenieklassen von {P}unkten von {S}himuramannigfaltigkeiten mit
  {W}erten in einem endlichen {K}\"orper.
\newblock {\em Math. Nachr.} 112:103--124.

\end{thebibliography}

\end{document}